\documentclass[12pt]{amsart}
\usepackage{amsmath,amsthm,enumerate,graphics,pstricks,amsfonts,latexsym,amsopn,verbatim,amscd,amssymb}
\usepackage{color}
\usepackage{psfrag}
\usepackage[all]{xy}
\usepackage{tikz}
\usepackage{pgfplots}
\usepackage{caption}
\usepackage{geometry}

\theoremstyle{plain}
\newtheorem{thm}{Theorem}[section]

\newtheorem{cor}[thm]{Corollary}

\theoremstyle{definition}

\begin{document}
	\title[Genus of NCCC-graphs of certain finite non-abelian groups]{Genus of NCCC-graphs of certain finite non-abelian groups}

	\author[R. Chakraborty and R. K. Nath]{Rishabh Chakraborty and Rajat  Kanti Nath*}
	\address{Rishabh Chakraborty, Department of Mathematical Science, Tezpur  University, Napaam -784028, Sonitpur, Assam, India. Department of Mathematics, Assam Engineering Institute, Chandmari, Guwahati-781003, Assam, India.}
	
	\email{rchakraborty2101@gmail.com}
	
	\address{Rajat  Kanti Nath, Department of Mathematical Science, Tezpur  University, Napaam -784028, Sonitpur, Assam, India.}
	
	\email{rajatkantinath@yahoo.com}

	\begin{abstract}
		Let ${G}$ be a finite non-abelian group. The non-commuting conjugacy class graph (abbreviated as NCCC-graph) of $G$ is a simple undirected graph whose vertex set is the set of conjugacy classes of non-central elements of $G$ and two distinct vertices $x^G$ and $y^G$ are adjacent  if $x'$ and $y'$ do not commute for all $x'\in x^G$ and $y'\in y^G$, where $x^G$ denotes the conjugacy classes of $x \in G$. In this paper, we compute the genus of NCCC-graphs of certain finite non-abelian groups and determine whether these graphs  are planar, toroidal, double-toroidal or triple-toroidal. 
	\end{abstract}

	\thanks{*Corresponding author}
	
	\maketitle

	\section{Introduction}
	
	Let $G$ be a finite non-abelian group with center $Z(G)$. We denote by $x^G$ the conjugacy class of an element $x \in G$. The non-commuting conjugacy class graph (abbreviated as NCCC-graph) of $G$, denoted by $\Gamma_G$, is a simple undirected graph whose vertex set consists of the conjugacy classes of the non-central elements of $G$, that is, $\{x^G : x \in G \setminus Z(G)\}$, and two distinct vertices $x^G$ and $y^G$ are adjacent if $x'y' \neq y'x'$ for all $x' \in x^G$ and $y' \in y^G$. The complement of this graph is the commuting conjugacy class graph (in short CCC-graph) of $G$, denoted by $CCC(G)$.

	The study of commuting conjugacy class graphs of groups was initiated by Herzog, Longobardi and Maj \cite{HLM} in 2009. In 2016, Mohammadian et al. \cite{MEFW-2016} characterized finite groups whose CCC-graphs are triangle-free. Subsequently, several structures of CCC-graphs of finite non-abelian groups were determined  \cite{SA-2020, SA-CA-2020, Salah-2020}. Using those structures of CCC-graphs,  Bhowal and Nath \cite{BN-2021, BN-2022, BN-2024} computed the genus, spectrum, Laplacian spectrum, signless Laplacian spectrum and their corresponding energies. They  also identified various groups whose CCC-graphs are planar, toroidal, double-toroidal, triple-toroidal, hyperenergetic, L-hyperenergetic or Q-hyperenergetic. Recently, Jannat and Nath \cite{JN-2025} computed various common neighbourhood spectra and  energies of CCC-graphs of several classes of finite non-abelian groups. 
	
	It is worth mentioning that NCCC-graphs of groups have not been studied as extensively. Jannat and Nath \cite{JaNa7-2024} explored several distance spectral properties and Wiener index of NCCC-graphs. Recently, Chakraborty, Jannat and Nath \cite{CJN-25} computed the  spectrum, Laplacian spectrum, signless Laplacian spectrum and their corresponding energies of NCCC-graphs, characterizing groups whose  NCCC-graphs are borderenergetic, L-borderenergetic, Q-borderenergetic, hyperenergetic, L-hyperenergetic or Q-hyperenergetic. However, the genus of NCCC-graphs of finite groups have not yet been studied.
	
	Let $\mathcal{G}$ be a simple graph. The \textit{genus} $\gamma(\mathcal{G})$ is the smallest integer $k \geq 0$ such that $\mathcal{G}$ can be embedded on an orientable surface obtained by attaching $k$ handles to a sphere. A graph $\mathcal{G}$ is
	called \textit{planar, toroidal, double-toroidal} or \textit{triple-toroidal} if $\mathcal{G}$ has genus $0, 1, 2$ or $3$, respectively. For positive integers $a$ and $b$, we denote by $K_a$ the complete graph on $a$ vertices and $K_{a\cdot b}$ the complete $a$-partite graph in which each partite set has size $b$ (so $K_{a\cdot 1} \cong K_a$ and $K_{2\cdot b} \cong K_{b\cdot b}$). More generally, $K_{a\cdot b, c}$ denotes the complete $(a+1)$-partite graph having $a$ partite sets of size $b$ and one partite set of size $c$ and $K_{a\cdot b, c\cdot d}$ denotes the complete $(a+c)$-partite graph having $a$ partite sets of size $b$ and $c$ partite sets of size $d$. Note that any complete multipartite graph with at least two non-empty partite sets is connected.

	In this paper, we compute genus of $\Gamma_G$ when $G$ is a finite non-abelian  group such that $\frac{G}{Z(G)}$ is isomorphic to $\mathbb{Z}_p \times \mathbb{Z}_p$ (for any prime $p$) or $D_{2m}$ (for any integer $m \geq 2$) and determine whether $\Gamma_G$ is planar, toroidal, double-toroidal or triple-toroidal. As a consequence, we  determine the genus and embeddability properties for NCCC-graphs of
	the dihedral group $D_{2m} = \langle x, y \mid x^m = y^2 = 1, yxy^{-1} = x^{-1} \rangle$ ($m \geq 2$), the dicyclic group $T_{4m} = \langle x, y \mid x^{2m} = 1, x^m = y^2, y^{-1}xy = x^{-1} \rangle$ ($m \geq 2$), the semidihedral group $SD_{8m} = \langle x, y \mid x^{4m} = y^2 = 1, yxy = x^{2m-1} \rangle$ ($m \geq 2$), the group $U_{(n,m)} = \langle x, y \mid x^{2n} = y^m = 1, x^{-1}yx = y^{-1} \rangle$ ($m \geq 3$, $n \geq 2$) and the group  $U_{6k} =\langle x, y \mid x^{2k} = y^3 = 1, x^{-1}yx = y^{-1} \rangle$ ($k \geq 2$). 
We also compute genus of $\Gamma_G$ and determine its   planarity, toroidality, double-toroidality and triple-toroidality for the groups  $V_{8m} = \langle x, y \mid x^{2m} = y^4 = 1, yx = x^{-1}y^{-1}, y^{-1}x = x^{-1}y \rangle$ ($m \geq 2$) and $G(p,m,n) = \langle x, y \mid x^{p^m} = y^{p^n} = [x,y]^p = 1, [x,[x,y]] = [y,[x,y]] = 1 \rangle $, where $p$ is prime, $m \geq 1$ and $n \geq 1$.
\section{Genus of NCCC-graphs}
Let $K_a$ be the complete graph on $a$ vertices. By \cite[Theorem 6.25]{whi-1973}, it is well-known that 
	\begin{equation}\label{genus-Ka}
		\gamma(K_a) = \left\lceil \frac{(a - 3)(a-4)}{12}\right
		\rceil
	\end{equation}
	for $a \geq 3$. 
	Also, by \cite[Theorem 6.26]{whi-1973}, if $K_{a, b}$ denotes the complete bipartite graph with parts of size  $a, b \geq 2$, then 
	\begin{equation}\label{genus-Ka,b}
		\gamma(K_{a, b}) = \left\lceil \frac{(a - 2)(b-2)}{4}\right
		\rceil.
	\end{equation}
	From the main theorem of \cite{whi-1969}, we also have
	\begin{equation}\label{genus-Kab,b,b}
		\gamma(K_{ab, b, b}) =  \frac{(ab- 2)(b-1)}{2}
	\end{equation}
	for all positive integers $a$ and $b$.
	From the main theorem of \cite{jun-1975} and \cite[p. 169]{whi-1973},   we have 
	\begin{equation}\label{genus-Kb,b,b,b}
		\gamma(K_{4 \cdot a}) = \begin{cases}  (a - 1)^2, & \text{if } a \neq 3\\
			                                    5, & \text{if } a = 3.
			                    \end{cases}
	\end{equation}
	Let $v(\mathcal{G})$ and $e(\mathcal{G})$ denote the vertex set and edge set of a finite simple undirected graph $\mathcal{G}$. If   $\mathcal{G}$ is connected and $|v(\mathcal{G})|\geq 3$  then, by \cite[Corollary 6.14]{whi-1973}, we have 
	\begin{equation}\label{genus geq}
		\gamma(\mathcal{G}) \geq  \frac{|e(\mathcal{G})|}{6}-\frac{|v(\mathcal{G})|}{2}+1.
	\end{equation}
\subsection{Groups $G$ such that $\frac{G}{Z(G)} \cong \mathbb{Z}_p \times \mathbb{Z}_p$}
	In this subsection, we consider NCCC-graphs of the groups whose central quotients are isomorphic to the group  $\mathbb{Z}_p \times \mathbb{Z}_p$, where  $p$ is a prime.
	\begin{thm}\label{Energy-NCCC1}
		Let $G$ be a finite non-abelian group with center $Z(G)$ such that $\frac{G}{Z(G)} \cong \mathbb{Z}_p \times \mathbb{Z}_p$, where $p$ is a prime, $|Z(G)| = z$ and $n = \frac{(p-1)z}{p}$. Then
		\begin{enumerate}
			\item $\Gamma_G$ is planar if and only if $(n, p) \in \{(1, 2), (1, 3), (2, 2)\}$.
			\item $\Gamma_G$ is toroidal if and only if $(n, p) \in \{(1, 5), (3, 2), (2, 3)\}$.
			\item $\Gamma_G$ is double-toroidal if and only if $(n, p) = (1, 7)$.
			
			\item $\Gamma_G$ is triple-toroidal if and only if $(n, p) = (4, 2)$.
			
			\item For all remaining pairs $(n, p)$ not listed in {\rm (a)--(d)}, the genus of $\Gamma_G$ is given by \[\gamma(\Gamma_G) = \begin{cases}
				\left\lceil \frac{(p - 2)(p-3)}{12}\right
				\rceil, &\text{if } p \geq 11, n = 1\\
				
				\frac{(n - 2)(n - 1)}{2}, &\text{if } n \geq 5, p = 2\\
				
				
				(n - 1)^2, &\text{if } n \geq 4, p = 3\\
				
				\geq 5, &\text{for all other values of } p, n .\\
				
			\end{cases}\]
		\end{enumerate}

%
%
%
%
%
%
%
%
	\end{thm}
	
	\begin{proof}
		By \cite[Theorem 3.1]{SA-2020},	we have $CCC(G) \cong (p + 1)K_n$, where $n = \frac{(p-1)z}{p}$.
		Taking the graph complement, it follows that $\Gamma_G \cong K_{(p + 1) \cdot n}$. Consider the following cases.

\medskip
\noindent\textbf{Case 1. $n = 1$.}

Here $\Gamma_G \cong K_{p + 1}$. Since  $p \geq 2$ we have $p + 1\geq 3$. Therefore, by (\ref{genus-Ka}), we have
\[
\gamma(K_{p + 1}) = \left\lceil \frac{(p - 2)(p - 3)}{12} \right\rceil.
\]
Clearly $\gamma(K_{p + 1}) = 0$ if $ p \in  \{2, 3\}$; $\gamma(K_{p + 1}) = 1$ if $ p = 5$; and $\gamma(K_{p + 1}) = 2$ if $ p = 7$.
For $p \geq 11$, we obtain
\[
\gamma(\Gamma_G) = \left\lceil \frac{(p - 2)(p - 3)}{12} \right\rceil \geq 6.
\]
Thus, for $n = 1$, $\Gamma_G$ is planar if and only if $p  \in  \{2, 3\}$; toroidal if and only if $p = 5$; and double-toroidal if and only if $p = 7$.

\medskip
\noindent\textbf{Case 2. $p = 2$ and $n \geq 2$.}

Here $\Gamma_G \cong K_{3 \cdot n} \cong K_{n, n, n}$. By (\ref{genus-Kab,b,b}) with $a= 1$ and $b = n$, we have
\[
\gamma(K_{3 \cdot n}) = \frac{(n - 2)(n - 1)}{2}.
\]
Clearly $\gamma(K_{3 \cdot n}) = 0$ if $ n = 2$; $\gamma(K_{3 \cdot n}) = 1$ if $ n = 3$; and $\gamma(K_{3 \cdot n}) = 3$ if $ n = 4$.
For $n \geq 5$, we have
\[
\gamma(\Gamma_G) = \frac{(n - 2)(n - 1)}{2} \geq 6.
\]
Thus, for $p = 2$, $\Gamma_G$ is planar if and only if $ n = 2$; toroidal if and only if $ n = 3$; and triple-toroidal if and only if $ n = 4$.

\medskip
\noindent\textbf{Case 3. $p = 3$ and $n \geq 2$.}

Here $\Gamma_G \cong K_{4 \cdot n} \cong K_{n, n, n, n}$.
By (\ref{genus-Kb,b,b,b}), we have $\gamma(K_{4 \cdot 2}) = 1$, $\gamma(K_{4 \cdot 3}) = 5$ and $\gamma(K_{4 \cdot n}) = (n - 1)^{2} \geq 9$ for $n \geq 4$. Thus, for $p = 3$, 
 $\Gamma_G$ is toroidal if and only if $n = 2$.

\medskip
\noindent\textbf{Case 4. $p \geq 5$ and $n \geq 2$.}

Note that $\Gamma_G \cong K_{(p + 1) \cdot n}$ is a connected simple graph with $|v(\Gamma_G)| = (p + 1)n \geq 12$ and $|e(\Gamma_G)| = \frac{p(p+1)n^{2}}{2}$. Using (\ref{genus geq}), we obtain
$$\gamma(K_{(p + 1) \cdot n}) \geq \frac{p(p+1)n^{2}}{12} - \frac{(p+1)n}{2} + 1.$$

Since the right-hand side is increasing in both $p\geq 5$ and $n \geq 2$, evaluating at $p = 5$ and $n = 2$ gives $\gamma(K_{(p + 1) \cdot n}) \geq 5$. Hence,  Clearly $\gamma(\Gamma_G) \geq 5$ for all $p \geq 5$ and $n \geq 2$. This completes the proof.
\end{proof}

\begin{cor}
Let $G$ be a non-abelian group of order $p^m$ and $|Z(G)| = p^{m-2}$. Then 
	
	\begin{enumerate}
		\item $\Gamma_G$ is planar if and only if $p = 2$ and $m \in  \{3, 4\}$.
		
		\item $\Gamma_G$ is toroidal if and only if $p = 3$ and $m =  3$.
		
		\item $\Gamma_G$ is never double-toroidal.
		
		\item $\Gamma_G$ is triple-toroidal if and only if $p = 2$ and $m = 5.$
		
		\item For all remaining pairs $(p, m)$ not listed in {\rm (a)--(d)},  \[\gamma(\Gamma_G) = \begin{cases}
			\frac{(2^{m - 3} - 2)(2^{m - 3} - 1)}{2}, &\text{if  $m \geq 5$ and $p = 2$}\\
			
			(2 \cdot 3^{m - 3} - 1)^2, &\text{if  $m \geq 4$ and $p = 3$}\\
			
			
			\geq 5, &\text{for all other values of  $p$ and $m$.}\\
			
		\end{cases}\]
		\end{enumerate}

\end{cor}

\begin{proof}
	Here $\left|\frac{G}{Z(G)} \right| = p^2$. Since $G$ is non-abelian, $\frac{G}{Z(G)}$ is non-cyclic. Therefore,
	$\frac{G}{Z(G)} \cong \mathbb{Z}_p \times \mathbb{Z}_p$. Moreover, $n = \frac{(p-1)|Z(G)|}{p} = (p-1)p^{m-3}$. Substituting this value of $n$ in Theorem \ref{Energy-NCCC1} yields the desired result.   
\end{proof}

\subsection{Groups $G$ such that $\frac{G}{Z(G)} \cong D_{2m}$}
In this subsection, we consider NCCC-graphs of the groups whose central quotients are isomorphic to the dihedral group  $D_{2m}$ for $m \geq 2$ (note that $D_4 \cong \mathbb{Z}_2 \times \mathbb{Z}_2$).

\begin{thm}\label{Energy-NCCC2}
Let $G$ be a finite group such that $\frac{G}{Z(G)} \cong D_{2m}$, where $m \geq 2$, and suppose   $|Z(G)| = z$. Then we have the following
\begin{enumerate}
\item When $m$ is even
\begin{enumerate}
\item $\Gamma_G$ is planar if and only if $z = 2$ and $m \geq 2$, or $(z, m) = (4, 2)$.
		
\item $\Gamma_G$ is toroidal if and only if $(z, m) = (6, 2)$. 
		
\item $\Gamma_G$ is double-toroidal if and only if $(z, m) = (4, 4)$.  
		
\item $\Gamma_G$ is triple-toroidal if and only if $(z, m) = (8, 2)$.  
		
\item  For all remaining pairs $(z, m)$ not listed in {\rm (i)--(iv)},
\[\gamma(\Gamma_G) = \begin{cases}
			m - 2, &\text{if  $z = 4$ and $m \geq 6$}\\
			
			3m - 5, &\text{if  $z = 6$ and $m \geq 4$}\\
			
			6m - 9, &\text{if  $z = 8$ and $m \geq 4$}\\
			
			\frac{((m - 1)z - 4)(z - 2)}{8}, &\text{if  $z \geq 10$ and $m \geq 2$.}\\			
		\end{cases}\]
\end{enumerate}
	
\item When $m$ is odd
	\begin{enumerate}
		\item $\Gamma_G$ is planar if and only if $z \in \{1, 2\}$ and $m \geq 3$.
		
		\item $\Gamma_G$ is toroidal if and only if $(z, m)  \in  \{(3, 3), (3, 5), (4, 3)\}$.
		
		\item $\Gamma_G$ is double-toroidal if and only if $(z, m) = (3, 7)$.
		
		\item $\Gamma_G$ is triple-toroidal if and only if $(z, m) \in  \{(3, 9), (4, 5), (5, 3)\}$.
		
		\item For all remaining pairs $(z, m)$ not listed in {\rm (i)--(iv)},
		\[\gamma(\Gamma_G) = \begin{cases}
			\left\lceil \frac{3m - 7}{8}\right
			\rceil, &\text{if  $z = 3$ and $m \geq 11$}\\
			
			m - 2, &\text{if  $z = 4$ and $m \geq 7$}\\
			
			\left\lceil \frac{15m - 27}{8}\right
			\rceil, &\text{if   $z = 5$ and $m \geq 5$}\\
			\left\lceil \frac{((m - 1)z - 4)(z - 2)}{8}\right
			\rceil, &\text{if  $z \geq 6$ and $m \geq 3$}.\\
			
		\end{cases}\]
	\end{enumerate}
\end{enumerate}	
\end{thm}
	
\begin{proof}
\rm{(a)} Suppose $m \geq 2$ is even. By \cite[Theorem 1.2]{Salah-2020}, $z$ is even and $CCC(G) \cong 2K_{\frac{z}{2}} \cup K_{\frac{(m - 1)z}{2}}$. Taking the complement, we have $\Gamma_G \cong K_{2 \cdot \frac{z}{2} , \frac{z(m - 1)}{2} }$. Consider the following cases.
		
\medskip
\noindent\textbf{Case 1. $z = 2$.} Here $\Gamma_G \cong K_{2 \cdot 1, (m - 1)} \cong K_{(m - 1), 1, 1}$. By (\ref{genus-Kab,b,b}) with $a = m - 1$ and $b = 1$, it follows that  $\gamma(\Gamma_G) = 0$ for all $m \geq 2$.
Thus $\Gamma_G$ is planar for all even $m \geq 2$ when $z = 2$.
		
\medskip
\noindent\textbf{Case 2. $z = 4$.} Here $\Gamma_G \cong K_{2 \cdot 2, 2(m - 1)} \cong K_{2(m - 1), 2, 2}$. For $m \geq 2$, applying (\ref{genus-Kab,b,b}) with $a = m-1$ and $b = 2$, we get
\[
\gamma(K_{2 \cdot 2, 2(m - 1)})= \frac{(2(m-1) - 2)(2-1)}{2} = m - 2.
\]
Clearly $\gamma(\Gamma_G) = 0$ if $ m = 2$; $\gamma(\Gamma_G) = 2$ if $ m = 4$ and $\gamma(\Gamma_G) = m-2 \geq 4$ for $m \geq 6$.
		
\medskip
\noindent\textbf{Case 3. $z = 6$.} Here $\Gamma_G \cong K_{2 \cdot 3, 3(m - 1)} \cong K_{3(m - 1), 3, 3}$. Applying (\ref{genus-Kab,b,b}) with $a = m - 1$ and $b = 3$, we get
\[
\gamma(K_{2 \cdot 3, 3(m - 1)})= \frac{(3(m - 1) -2)(3 - 1)}{2} = 3m - 5.
\]
Thus $\gamma(\Gamma_G) = 1$ if $ m = 2$ and $\gamma(\Gamma_G) = 3m - 5 \geq 7$ for $m \geq 4$.
	
\medskip
\noindent\textbf{Case 4. $z = 8$.} Here $\Gamma_G \cong K_{2 \cdot 4, 4(m - 1)} \cong K_{4(m - 1), 4, 4}$. Applying  (\ref{genus-Kab,b,b}) with $a = m - 1$ and $b = 4$, we get
\[
\gamma(K_{2 \cdot 4, 4(m - 1)})= \frac{(4(m - 1) - 2)(4 - 1)}{2} = 6m - 9.
\]
Thus $\gamma(\Gamma_G) = 3$ if $ m = 2$ and $\gamma(\Gamma_G) = 6m - 9 \geq 15$ for $m \geq 4$.

\medskip
\noindent\textbf{Case 5. $z \geq 10$.}
Applying (\ref{genus-Kab,b,b}) with $a = m - 1$ and $b = \frac{z}{2}$, we get 
\[
\gamma(K_{2 \cdot \frac{z}{2} , \frac{z(m - 1)}{2} }) = \frac{((m - 1)z - 4)(z - 2)}{8} \geq 6.
\]
Combining Cases 1--5 establishes part $(a)$.
		
\rm{(b)} Suppose  $m \geq 3$ is odd.  By \cite[Theorem 1.2]{Salah-2020}, we have $CCC(G) \cong K_z \cup K_{\frac{(m - 1)z}{2}}$ and hence $\Gamma_G \cong K_{z, \frac{(m - 1)z}{2}}$. Consider the following cases.
		
\medskip
\noindent\textbf{Case 1. $z = 1$.}
Here   $\Gamma_G \cong K_{1, \frac{(m - 1)}{2}}$ is a star graph, which is planar  $(\gamma(\Gamma_G) = 0)$ for all odd $m \geq 3$.

\medskip
\noindent\textbf{Case 2. $z = 2$.} Here $\Gamma_G \cong K_{2, (m - 1)}$. Since $m \geq 3$ we have $m-1 \geq 2$, so by  (\ref{genus-Ka,b}),  $\gamma(\Gamma_G) = 0$ for all odd $m \geq 3$.
		
\medskip
\noindent\textbf{Case 3. $z = 3$.}
Here $\Gamma_G \cong K_{3, \frac{3(m - 1)}{2}}$. For odd $m \geq 3$, applying (\ref{genus-Ka,b}), we get
		\[
		\gamma(K_{3, \frac{3(m - 1)}{2}})= \left\lceil \frac{3m - 7}{8}\right
		\rceil.
		\]
Therefore, $\gamma(\Gamma_G) = 1$ if $ m \in \{3, 5\}$; $\gamma(\Gamma_G) = 2$ if $ m = 7$; $\gamma(\Gamma_G) = 3$ if $ m = 9$ and $\gamma(\Gamma_G) = \left\lceil \frac{3m - 7}{8}\right
\rceil \geq 4$ for $m \geq 11$.
		
\medskip
\noindent\textbf{Case 4. $z = 4$.}
Here $\Gamma_G \cong K_{4, 2(m - 1)}$. By (\ref{genus-Ka,b}), we get
		\[
		\gamma(K_{4, 2(m - 1)})= \left\lceil \frac{2(2m -4)}{4} \right\rceil = m - 2.
		\]
Thus $\gamma(\Gamma_G) = 1$ if $ m = 3$; $\gamma(\Gamma_G) = 3$ if $ m = 5$ and $\gamma(\Gamma_G) = m - 2 \geq 5$ for $m \geq 7$.
%
\medskip
\noindent\textbf{Case 5. $z = 5$.} Here $\Gamma_G \cong K_{5, \frac{5(m - 1)}{2}}$. Using (\ref{genus-Ka,b}), we get
		\[
		\gamma(K_{5, \frac{5(m - 1)}{2}})= \left\lceil \frac{15m - 27}{8}\right
		\rceil.
		\]
Thus $\gamma(\Gamma_G) = 3$ if $ m = 3$ and $\gamma(\Gamma_G) = \left\lceil \frac{(15m - 27)}{8}\right
\rceil \geq 6$ for $m \geq 5$.
		
\medskip
\noindent\textbf{Case 6. $z \geq 6$.} Applying (\ref{genus-Ka,b}), we get 
\[
\gamma(K_{z, \frac{(m - 1)z}{2}}) = \left\lceil \frac{((m - 1)z - 4)(z - 2)}{8}\right
		\rceil \geq 4.
\]		
Combining Cases 1--5 establishes part $(b)$.
\end{proof}

\begin{cor}
Consider the dihedral group $G = D_{2m}$, where $m \geq 3$. Then  $\Gamma_G$ is planar for all all $m \geq 3$.
\end{cor}
\begin{proof}
It is well-known that $|Z(D_{2m})| = 2$ with $\frac{D_{2m}}{Z(D_{2m})} \cong D_{2 \times \frac{m}{2}}$ when $m$ is even and $|Z(D_{2m})| = 1$ with $\frac{D_{2m}}{Z(D_{2m})} \cong D_{2m}$ when $m$ is odd. Therefore, the result follows from Theorem \ref{Energy-NCCC2}(a)(i) and b(i).
\end{proof}
	
\begin{cor}
Consider the dicyclic group $G = T_{4m}$, where $m \geq 2$.	Then  $\Gamma_G$ is planar for all $m\geq 2$.
\end{cor}
	
\begin{proof}
We have $|Z(T_{4m})|= 2$ and  $\frac{T_{4m}}{Z(T_{4m})} \cong D_{2m}$. Therefore, the result follows from Theorem \ref{Energy-NCCC2}(a)(i) and b(i) with $z = 2$.
\end{proof}
	
\begin{cor}\label{genus-Un,m}
Consider the group $G = U_{(n,m)}$, where $m \geq 3$ and $n \geq 2$.	
\begin{enumerate}
\item When $m$ odd.
\begin{enumerate}
\item $\Gamma_G$ is planar if and only if $n = 2$ and $m \geq 3$.
			
\item $\Gamma_G$ is toroidal if and only if $(n, m) \in \{(3, 3), (3, 5), (4, 3)\}$.
			
\item $\Gamma_G$ is double-toroidal if and only if $(n, m) = (3, 7)$.
			
\item $\Gamma_G$ is triple-toroidal if and only if $(n, m) \in \{(3, 9), (4, 5), (5, 3)\}$.
			
\item For all remaining pairs $(n, m)$ not listed in \rm {(i)--(iv)},
 \[\gamma(\Gamma_G) = \begin{cases}
				\left\lceil \frac{3m - 7}{8}\right
				\rceil, &\text{if } n = 3 \text{ and } m \geq 11\\
				
				m - 2, &\text{if } n = 4 \text{ and } m \geq 7\\
				
				\left\lceil \frac{15m - 27}{8}\right
				\rceil, &\text{if } n = 5 \text{ and } m \geq 5\\

				\left\lceil \frac{((m - 1)n - 4)(n - 2)}{8}\right
				\rceil, &\text{if } n \geq 6 \text{ and } m \geq 3.\\				
			\end{cases}\]
\end{enumerate}
\item  When $m$ is even and $\frac{m}{2}$ is odd
		\begin{enumerate}
			\item $\Gamma_G$ is never planar.
			
			\item $\Gamma_G$ is toroidal if and only if $(n, m) = (2, 6)$.
			
			\item $\Gamma_G$ is never double-toroidal.
			
			\item $\Gamma_G$ is triple-toroidal if and only if $(n, m) = (2, 10)$.
			
			\item For all remaining pairs $(n, m)$ not listed in \rm {(i)--(iv)},
			 \[\gamma(\Gamma_G) = \begin{cases}
				\left\lceil \frac{m - 4}{2}\right
				\rceil, &\text{if } n = 2 \text{ and } m \geq 14\\

				\left\lceil \frac{((m - 2)n - 4)(n - 1)}{4}\right
				\rceil, &\text{if } n \geq 3 \text{ and } m \geq 6.\\
				
			\end{cases}\]
		\end{enumerate}
\item When  $m$ is even and $\frac{m}{2}$ is even
		\begin{enumerate}
			\item $\Gamma_G$ is planar if and only if $(n, m) = (2, 4)$.
			
			\item $\Gamma_G$ is toroidal if and only if $(n, m) = (3, 4)$.
			
			\item $\Gamma_G$ is double-toroidal if and only if $(n, m) = (2, 8)$.
			
			\item[\rm{(iv)}] $\Gamma_G$ is triple-toroidal if and only if $(n, m) = (4, 4)$.
			
			\item For all remaining pairs $(n, m)$ not listed in \rm {(i)--(iv)}, 
			\[\gamma(\Gamma_G) = \begin{cases}
				\frac{m - 4}{2}, &\text{if } n = 2 \text{ and } m \geq 12\\
				
				\frac{3m - 10}{2}, &\text{if } n = 3 \text{ and } m \geq 8\\
				
				3m - 9, &\text{if } n = 4 \text{ and } m \geq 8\\
				
				\frac{((m - 2)n - 4)(n - 1)}{4}, &\text{if } n \geq 5 \text{ and } m \geq 4.\\				
			\end{cases}\]
		\end{enumerate}
\end{enumerate}
	\end{cor}
	
\begin{proof}
We know that if $m$ is odd then $Z(U_{(n,m)}) = \langle x^2\rangle$ has order $z = n$ and $\frac{U_{(n,m)}}{Z(U_{(n,m)})} \cong D_{2m}$ and if $m$ is even then $Z(U_{(n,m)}) = \langle x^2, y^{m/2}\rangle$ has order $z = 2n$ and  $\frac{U_{(n,m)}}{Z(U_{(n,m)})} \cong D_{2 \times \frac{m}{2}}$. Therefore, applying Theorem \ref{Energy-NCCC2}, we get the required result.
\end{proof}
	
\begin{cor}
Consider the group $G = U_{6k}$, where $k \geq 2$. Then  
\begin{enumerate}
\item $\Gamma_G$ is planar if and only if $k = 2$.
\item $\Gamma_G$ is toroidal if and only if $k \in \{3, 4\}$.
\item $\Gamma_G$ is never double-toroidal.
\item $\Gamma_G$ is triple-toroidal if and only if $k =5$.
\item $\gamma(\Gamma_G) = \left\lceil \frac{(m - 2)^2}{4}\right\rceil \geq 4$ for all $k \geq 6$.
\end{enumerate}
\end{cor}

\begin{proof}
We have $ U_{6k} = U_{(k, 3)}$. Therefore,  putting $n = 3$ in Corollary \ref{genus-Un,m},  we get the required result.
\end{proof}	
	
\begin{cor}
Consider the semidihedral group $G = SD_{8m}$, where $m \geq 2$. 
\begin{enumerate}
\item When $m$ is even, $\Gamma_G$ is planar.
\item When $m$ is odd,
\begin{enumerate}
\item $\Gamma_G$ is never planar.
\item $\Gamma_G$ is toroidal if and only if  $m =  3$.
\item $\Gamma_G$ is never double-toroidal.
\item $\Gamma_G$ is triple-toroidal if and only if $m =  5$.
\item $\gamma(\Gamma_G) = m - 2$ for all $m \geq 7$. 
\end{enumerate}
\end{enumerate}
\end{cor}
\begin{proof}
We know that if $m$ is even then $|Z(SD_{8m})| = 2$ and $\frac{SD_{8m}}{Z(SD_{8m})} \cong D_{2 \times 2m}$; and if $m$ is odd then $|Z(SD_{8m})| = 4$ and $\frac{SD_{8m}}{Z(SD_{8m})} \cong D_{2m}$.  Therefore, applying  Theorem \ref{Energy-NCCC2}(a) with $z = 2$ when  $m$ is even and Theorem \ref{Energy-NCCC2}(b) with $z = 4$ when  $m$ is odd, we get the required result.
	\end{proof}

\subsection{The groups $V_{8m}$ and $G(p, m, n)$}	
\begin{thm}
Consider the group $G = V_{8m}$, where  $m \geq 2$.
\begin{enumerate}		
\item  When $m$ is even,
\begin{enumerate}
\item $\Gamma_G$ is planar if and only if  $m =  2$.
\item $\Gamma_G$ is never toroidal.
\item $\Gamma_G$ is double-toroidal if and only if  $m =  4$.
\item $\Gamma_G$ is never triple-toroidal.
\item $\gamma(\Gamma_G) = m - 2$ for all $m \geq 6$. 
\end{enumerate}
\item When $m$ is odd, $\Gamma_G$ is  planar for all $m \geq 3$.
\end{enumerate}
\end{thm}
	
\begin{proof}
 \rm{(a)} Suppose $m \geq 2$ is even. By \cite[Proposition 2.4]{SA-CA-2020},	we have $CCC(V_{8m}) = 2K_2 \cup K_{2m - 2}$. Therefore, $\Gamma_G \cong K_{2 \cdot 2 , 2m - 2} \cong K_{2m - 2, 2, 2}$. Applying (\ref{genus-Kab,b,b}) with $a = m -1$ and $b = 2$, we get
 \[
\gamma(\Gamma_G) = \frac{(2(m - 1) - 2)(2 - 1)}{2} =  m - 2.
 \]
Clearly,  $\gamma(\Gamma_G) = 0$ if $m = 2$;  $\gamma(\Gamma_G) = 2$ if $m = 4$ and $\gamma(\Gamma_G) = m - 2$ for all $m \geq 6$.
%
%
%
%
%
%
%
		
\rm{(b)} Suppose $m \geq 3$ is odd. By \cite[Proposition 2.4]{SA-CA-2020}, we have $\Gamma_{V_{8m}} \cong K_{2 \cdot 1 , 2m - 1} \cong K_{2m - 1, 1, 1}$. Applying (\ref{genus-Kab,b,b}) with $a = 2m -1$ and $b = 1$, we get $\gamma(\Gamma_G) = 0$ for all $m \geq 3$.
Thus $\Gamma_G$ is planar whenever $m$ is odd.
\end{proof}
	
\begin{thm}
Let $G = G(p, m, n)$, where $p$ is prime and $m, n \geq 1$. Then 
\begin{enumerate}
\item $\Gamma_G$ is planar if and only if $(p, m, n) \in \{(2, 1, 1), (2, 2, 1)\}$.
\item $\Gamma_G$ is toroidal if and only if $(p, m, n) \in \{(3, 1, 1), (2, 1, 2)\}$.
\item $\Gamma_G$ is never double-toroidal.
\item $\Gamma_G$ is triple-toroidal if and only if $(p, m, n) = (2, 3, 1)$.
\item $\gamma(\Gamma_G) \geq 4$ for all other values of $p, m, n$.
\end{enumerate}
\end{thm}
\begin{proof}
By \cite[Proposition 2.6]{SA-CA-2020}, we have
		\[
		CCC(G) \cong (p^n - p^{n-1})K_{p^m - p^{m-1}} \cup K_{p^{n-1}(p^m - p^{m-1})} \cup K_{p^{m-1}(p^n - p^{n-1})}.
		\]
Taking the graph complement we get		
\[
\Gamma_G \cong K_{(p^n - p^{n-1}) \cdot (p^m - p^{m-1}) , 2 \cdot (p^{m + n -1} - p^{m + n - 2})}.
\] 
We consider the following cases based on $n \geq 1$.
		
\medskip
\noindent \textbf{Case 1.} $n = 1$. Here $p^n - p^{n-1} = p - 1$ and $p^{n - 1}(p^m - p^{m-1}) = p^{m - 1}(p^n - p^{n-1}) =  p^{m - 1}(p - 1)$. Hence,   $\Gamma_G \cong K_{(p + 1) \cdot p^{m - 1}(p - 1)}$.

\medskip
\noindent \textbf{Subcase 1.1.}  $m = 1$. We have  $\Gamma_G \cong K_{(p + 1) \cdot (p - 1)}$.	If $p = 2$ then $\Gamma_G \cong K_{3 \cdot 1} \cong K_3$. Therefore, $\gamma(\Gamma_G) = 0$. If $p = 3$ then $\Gamma_G \cong K_{4 \cdot 2}$. Therefore, $\gamma(\Gamma_G) = 1$ by (\ref{genus-Kb,b,b,b}). If $p \geq 5$ then  $\Gamma_G$ is connected with $|v(\Gamma_G)| = p^2 - 1 \geq 24$ and  $|e(\Gamma_G)| = \frac{p(p +1)(p - 1)^2}{2}$.  Using (\ref{genus geq}), we get
\[
\gamma(K_{(p + 1) \cdot (p - 1)}) \geq \frac{p(p+1)(p - 1)^{2}}{12} - \frac{(p+1)(p - 1)}{2} + 1 \geq 29.
\]

\medskip
\noindent \textbf{Subcase 1.2.}	$m = 2$. We have $\Gamma_G \cong K_{(p + 1) \cdot p(p - 1)}$. If $p = 2$ then $\Gamma_G \cong K_{3 \cdot 2}$. Therefore, by (\ref{genus-Kab,b,b}), it follows that $\gamma(\Gamma_G) = 0$. If $p \geq 3$, applying (\ref{genus geq}), we get 
\[
\gamma(K_{(p + 1) \cdot p(p - 1)}) \geq \frac{p^3(p+1)(p - 1)^{2}}{12} - \frac{(p+1)p(p - 1)}{2} + 1 \geq 25.
\]
\medskip
\noindent \textbf{Subcase 1.3.} $m = 3$.  We have $\Gamma_G \cong K_{(p + 1) \cdot p^2(p - 1)}$. If $p = 2$ then $\Gamma_G \cong K_{3 \cdot 4}$. Therefore,  $\gamma(\Gamma_G) = 3$ by (\ref{genus-Kab,b,b}). If $p \geq 3$ then, applying (\ref{genus geq}), we get 
\[
\gamma(K_{(p + 1) \cdot p^2(p - 1)}) \geq \frac{p^5(p+1)(p - 1)^{2}}{12} - \frac{(p+1)p^2(p - 1)}{2} + 1 \geq 289.
\]

\medskip
\noindent \textbf{Subcase 1.4.} $m \geq 4$. Applying (\ref{genus geq}), we get
\[
\gamma(K_{(p + 1) \cdot p^{m - 1}(p - 1)}) \geq \frac{p^{2m - 1}(p+1)(p - 1)^{2}}{12} - \frac{(p+1)p^{m-1}(p - 1)}{2} + 1 \geq 21.
\]
Therefore, when $n = 1$, $\Gamma_G$ is planar if and only if $(p, m) \in \{(2, 1), (2, 2)\}$; toroidal if and only if $(p, m) = (3, 1)$; and triple-toroidal if and only if $(p, m) = (2, 3)$.

\medskip		
\noindent \textbf{Case 2.} $n = 2$. Here $\Gamma_G \cong K_{(p^2 - p) \cdot p^{m - 1}(p - 1), 2 \cdot (p^{m + 1} - p^m)}$.

\medskip
\noindent \textbf{Subcase 2.1.} $m = 1$. We have $\Gamma_G \cong K_{(p^2 - p) \cdot (p - 1), 2 \cdot p(p - 1)}$. If $p = 2$ then $\Gamma_G \cong K_{2 \cdot 1, 2 \cdot 2} \cong K_{2, 2, 1, 1}$. By \cite[Theorem 3.5]{su-2025}, we get $\gamma(\Gamma_G) = 1$. If $p \geq 3$ then applying (\ref{genus geq}), we get 
\[
\gamma(K_{(p^2 - p) \cdot (p - 1), 2 \cdot p(p - 1)}) \geq \frac{p(p-1)(p^4 + p^3 - 4p^2 + 3p - 1)}{12} - \frac{p(p^2 - 1)}{2} + 1 \geq 240.
\]

\medskip
\noindent \textbf{Subcase 2.2.} $m \geq 2$. Applying  (\ref{genus geq}), we get
\[
\gamma(K_{(p^2 - p) \cdot p^{m - 1}(p - 1), 2 \cdot (p^{m + 1} - p^m)}) \geq \frac{p^{2m-1}(p-1)^2(p^3 + 2p^2 - 2p + 1)}{12} - \frac{p^m(p^2-1)}{2} + 1.
\]
Since the right-hand side is strictly increasing in $m \geq 2$ and $p \geq 2$, evaluating at $(p, m) = (2, 2)$, we get	$\gamma(K_{(p + 1) \cdot p^{m - 1}(p - 1)}) \geq 4$.

Therefore, when $m = 2$,  $\Gamma_G$ is toroidal if and only if $(p, m) = (2, 1)$ and $\gamma(\Gamma_G) \geq 4$ otherwise.

\medskip		
\noindent \textbf{Case 3.} $n \geq 3$. Here $\Gamma_G \cong K_{(p^n - p^{n-1}) \cdot (p^m - p^{m-1}) , 2 \cdot (p^{m + n -1} - p^{m + n - 2})}$. Applying (\ref{genus geq}), we get 
\[
\gamma(\Gamma_G) \geq \frac{p^{2m+n-3}(p-1)^2\left[p^{n-1}(p^2 + 2p - 1) - (p-1)\right]}{12} - \frac{p^{m+n-2}(p^2 - 1)}{2} + 1.
\]
Since the right-hand side is strictly increasing in $p \geq 2$, $m \geq 1$ and $n \geq 2$, evaluating at $(p, m, n) = (2, 1, 3)$, we get	$\gamma(\Gamma_G) \geq \frac{4 \cdot 1 
\cdot (4 \cdot 7 - 1)}{12} - \frac{4 \cdot 3}{2} + 1 = 4$. Hence, $\gamma(\Gamma_G) \geq 4$ for all $n \geq 3$, $m \geq 1$ and $p \geq 2$. This completes the proof.
\end{proof}
	
We conclude this paper with the following characterization of $\Gamma_G$ for all group families considered above.
\begin{cor}
Let $G$ be one of the groups $D_{2m} (m \geq 3), T_{4m} (m \geq 2), SD_{8m} (m \geq 2),  U_{6k} (k \geq 2), V_{8m} (m \geq 2), U_{(n,m)} (m \geq 3, n \geq 2)$ or $G(p, m, n)$ ($p$ prime, $m, n \geq 1$). Then
\begin{enumerate}
\item $\Gamma_G$ is planar if and only if $G$ is isomorphic to $D_{2m} (m \geq 3), T_{4m} (m \geq 2)$, $SD_{8m}$ ($m \geq 2$ even), $V_{8m}$ ($m \geq 3$ odd),  $V_{16}$, $U_{12}$, $U_{(2,m)}$ ($m \geq 3$ odd), $U_{(2,4)}, G(2,1,1)$ or $G(2,2,1)$.
			
\item $\Gamma_G$ is toroidal if and only if  $G$ is isomorphic to  $SD_{24}$, $U_{18}$, $U_{24}$, $U_{(3,3)}$, $U_{(3,5)}$, $U_{(4,3)}$, $U_{(2,6)}$, $U_{(3,4)}, G(3,1,1)$ or $G(2,1,2)$. 
			
\item $\Gamma_G$ is double-toroidal if and only if $G$ is isomorphic to $V_{32}, U_{(3,7)}$ or $U_{(2,8)}$.  
			
\item $\Gamma_G$ is triple-toroidal if and only if $G$ is isomorphic to $SD_{40}$, $U_{30}$, $U_{(3,9)}$, $U_{(4,5)}$, $U_{(5,3)}$, $U_{(2,10)}$, $U_{(4,4)}$ or $G(2,3,1)$. 
\end{enumerate}
\end{cor}

					
					
					
					
					
					
					
					

				\end{document}